# The Blackwell-Cover Guessing Strategy for Arbitrary Probability Spaces - II

By James D. Stein

Department of Mathematics and Statistics, California State University (Long Beach)

**Abstract:** We show that there is a Blackwell-Cover Guessing Strategy for arbitrary probability spaces which enables guesser to successfully guess with probability $> 1/N$ which of $N$ subsets in different $\sigma$-fields from different sample spaces has the largest probability based on a single observation of a random point in one of the sample spaces. The same technique also suffices to successfully guess with probability $> 1/N$ which of the $N$ subsets has the smallest probability.

We also examine several different well-known strategies using two or three observations in the case where we are trying to guess which of two subsets in two $\sigma$-fields has the larger probability. None of the two observation strategies is superior to the others, or to the one observation strategy, but one of the three observation strategies (Switch on Failure) is superior to the others, and to the one and two observation strategies.

We also derive formulas for the probability of a successful trifecta prediction (guessing the exact order of three different set probabilities in three sample spaces) using only one or two observations. The success probability for the two observation strategy in all cases dominates the better of the one observation strategies, and all strategies yield better than the 1/6 probability that would be expected for a completely random guess of the exact order.

We also note that the Blackwell-Cover Guessing Strategy described in this paper enables any guessing strategy in which a tie is broken by the flip of a fair coin to be improved if the coin flip is replaced by an appropriate Blackwell-Cover guess – although this does require an additional observation.

## Section I -The Blackwell-Cover Guessing Strategy with a Single Observation

The surprising scope of the following theorem is exceeded only by the simplicity of its proof.

**Theorem 1 –** Let $S_k$ be a set, let $\mathscr{F}_k$ be a σ-field of subsets of $S_k$, $P_k$ a probability measure on $\mathscr{F}_k$ for $k = 1,2,..,N$. If we choose x randomly in $S_k$ and $E \in \mathscr{F}_k$, $P_k(E)$ denotes the probability that x will belong to E. Let $A_k$ belong to $\mathscr{F}_k$ for $k=1,2,\ldots,N$ and have different probabilities, we describe a Blackwell-Cover Guessing Strategy which guesses the set $A_k$ having maximum value of the $P_j(A_j)$ for $1 \leq j \leq N$, and guesses successfully with probability $> 1/N$. Choose one of the sets $A_j$ equiprobably, and choose x randomly in $S_j$. If x belongs to the chosen set, guess that it has the maximum value of $P_j(A_j)$, otherwise guess one of the other sets randomly uniformly.. If $P_k(A_k)$ is the maximum value, then $\frac{1}{N}(1 + P_k(A_k) - \text{average}\{P_j(A_j)|j \neq k\})$ is the success probability of the guess.

**Proof:** With probability $1/N$, the set $A_k$ will be chosen equiprobably, and the combined probability that $A_k$ will be chosen equiprobably and the guess will be successful is $P_k(A_k)/N$. If $j \neq k$, the combined probability that $A_j$ will be chosen, x will not belong to $A_j$, and the random uniform choice of the other $N-1$ sets will select $A_k$ is $\frac{1}{N}(1 - Pj(A_j))\frac{1}{N-1}$. So the probability that the guess will be successful using this strategy is

$$\frac{1}{N}\left(P_k(A_k) + \frac{1}{(N-1)}\sum_{j \neq k}(1 - P_j(A_j)\right) = \frac{1}{N}(1 + P_k(A_k) - \text{average}\{P_j(A_j)|j \neq k\})$$

This completes the proof. █

This strategy can be surprisingly effective. For instance, if we have three sets with probabilities 0.8, 0.4, and 0.2, this strategy has a probability of 0.5 of guessing the set with the largest probability.

**Cor. 1.1 –** Under the hypotheses of Theorem 1, we can modify the strategy to guess the smallest of the $P_j(A_j)$ by choosing one of the N sets equiprobably at random, and then choosing x in the associated sample space, guessing that the set we have chosen has the smallest value of the $P_j(A_j)$ if x lies outside the chosen set, and choosing randomly uniformly from among the other sets if x lies inside the chosen set. If $P_k(A_k)$ is the smallest of the probabilities, this strategy results in a successful guess with probability $\frac{1}{N}\left(1 - P_k(A_k) + \text{average}\{P_j(A_j)|j \neq k\}\right) > 1/N$.

**Proof:** The same as for Theorem 1, with the expression $1 - P_k(A_k)$ replacing $P_k(A_k)$ and $P_j(A_j)$ replacing $1 - P_j(A_j)$. █

**Example 1 (Probabilistic Entanglement) –** You have access to a jar containing an assortment of radioactive atoms, the medical records of the inhabitants of Philadelphia, and a one-armed bandit of unknown provenance. You are allowed one observation of one of these three sample spaces to guess which of the following events has the greatest probability – a random atom selected from the jar will decay within the next hour (event $A_1$), a random Philadelphian got the flu last winter (event $A_2$), or a single pull of the one-armed bandit will result in a payoff (event $A_3$). Remove the clubs from a deck of cards (nobody likes clubs), shuffle thoroughly, and pick one card at random. If the card is a diamond, select a random atom from the jar and define a success to be that the atom decays in the next hour. If the card is a heart, pick a random Philadelphian and define a success to be that he got the flu last winter (although he may not consider it a success). If the card is a spade, try a single pull of the slot machine, defining a success as receiving a payoff. We shall use the term ‘target set’ in the future to denote the set for which we are attempting to ascertain whether the random observation lies in it. For example, if a diamond is selected, the target set is the set of all atoms in the jar which decay in the next hour.

If the result of the trial is a success, guess that the target set has the largest probability; if not, flip a fair coin to choose between the two remaining sets. This strategy will guess the set with the largest probability more often that 1/3 of the time.

We use the phrase ‘probabilistic entanglement’ to distinguish it from the true entanglement discussed in quantum mechanics. Although there is no causal connection between the sample spaces of Example 1, the Blackwell-Cover Guessing Strategy outlined in Theorem 1 nonetheless enables us to make a statement about totally unrelated events with success probability greater than chance. Phil Everson has observed to the author that this has the same flavor as the Stein Paradox ([3]), which even works when the quantities are completely unrelated—like estimating office temperature, sandwich prices, and cat weights together. (note – Stein of Stein’s Paradox is not the same Stein as the author of this article).

**Example 2 (Breaking Ties) –** Many strategies find themselves confronted with ties in making decisions, and these are often resolved by flipping a fair coin (in the case of two alternatives), or the equivalent. Assuming that the constraints of the problem allow an extra observation, one can break the tie by using the procedure outlined in Theorem 1. Assuming one of the alternatives is superior, doing so will strictly improve the success probability of that strategy.

## Guessing a Trifecta Order with One Observation

Suppose we have only one observation in which to guess which is the largest, middle and smallest of three sets whose probabilities have values $a > b > c$. The straightforward way to use Theorem 1 is simply to use it to guess which of the three sets have the largest probability, and then flip a fair coin to determine which of the other two is the smallest of the three. From Theorem 1, the probability of guessing the trifecta order using this strategy is $1/6 (1 + a – (b+c)/2)$.

However, Cor. 1.1 suggests that an alternate strategy may be superior. Choose one of the three sets equiprobably, and make an observation in its associated sample space. If the observation lies within the target set, guess that the target set has probability $a$; if not, guess that it has probability $c$. Then order the other two sets by flipping a fair coin to decide middle and smallest of the three when the observation lies within the target set, or largest and middle of the three when the observation lies outside the target set. If the target set has probability $a$, the combined probability of choosing this set and the random observation lying within it is $a/3$, so the probability of correctly guessing the trifecta order is $a/6$. If the target set has probability $c$, the combined probability of choosing this set and the random observation lying outside of it is $(1-c)/3$, so the probability of correctly guessing the trifecta order is $(1-c)/6$. So $1/6 (1 + a – c)$ is the probability of guessing the trifecta order using this strategy. Since $– c/6 > - (b + c)/12$, we see that using this strategy is superior to the straightforward one of simply using the procedure outlined in Theorem 1 to guess the largest, and then using a fair coin to decide which of the remaining two sets has the smallest probability.

## Section II – Blackwell-Cover Guessing Strategies for Two Sets Given Two Observations

We summarize the results obtained in ([6]) in this case. The results for Strategies 1 and 2 in this section were obtained in ([6]) when the sets came from a single $\sigma$-field on the same sample space and there was only one probability measure, but the mathematics is identical and so no proofs will be given for these strategies. We repeat them here because those two strategies serve as a springboard for some of the strategies covered in the next section.

The single-observation Blackwell-Cover Guessing Strategy can be described by the phrase “stay on success, switch on failure.” What is “staying” or “switching” is the initial equiprobable choice of which is larger. This is an envelope (as in the original Blackwell-Cover Guessing Strategy ([1], [2]), a coin (the Blackwell-Cover Guessing Strategy for Bernoulli trials ([5])), or sets in $\sigma$-fields (this paper).

Throughout this section, we let $a = P_1(A_1)$ and $b = P_2(A_2)$. We assume WLOG that $a > b$.

## Strategy 1 – Stay on Success

For the first strategy, which we abbreviate by the phrase Stay on Success, we first equiprobably select one of the two sets, and make two observations. If both observations yield elements belonging to the target set, we guess that the target set is the set with the larger probability. If both elements lie outside the target set, we guess that the other set is the one with the larger probability. If one element lies inside the target set and the other lies outside the target set, we flip a fair coin to guess which set has the larger probability.

## Strategy 2 - Switch on Failure

In this strategy, we choose one of the two sets equiprobably and perform the first of the two observations. If the first element observed belongs to the target set, we then randomly observe the second element from the same sample space as the target set. If the second element also belongs to the target set, we guess that the target set has the larger probability. If the second element does not belong to the target set, we flip a fair coin to guess which set has the larger probability.

If the first element does not belong to the target set, we “switch on failure”, switching our choice of target set to the other set. If the second element belongs to the (new) target set, we guess that the (new) target set is the one with the higher probability. If the second element does not belong to the (new) target set, we flip a fair coin to guess which set has the larger probability.

**Theorem 2 –** The success probability of two observation Stay on Success is $½ (1 + a – b)$. The success probability of two observation Switch on Failure is $½ + ¼ (a - b)(1 + a + b)$.

**Proof:** As noted, identical to those given in ([6]). █

As can be seen from the above formulas, Switch on Failure is superior to Stay on Success if $a + b > 1$, and is inferior if $a + b < 1$.

### Strategy 3 – Two Blackwell-Cover Guesses

Conduct two separate Blackwell-Cover guesses (use the strategy in Theorem 1 twice). If both result in guessing the same set has the larger probability, guess that that set has the larger probability. If the two result in guessing each set once, flip a coin to decide. The probability of a successful guess using this strategy is seen to be

$$(½ (1 + a – b))^2 + ½ (2( (½ (1 + a - b)) (½ (1 + b – a))) = ¼ (1 + a – b)((1 + a – b) + (1 + b – a))$$

$$= ½ (1 + a – b)$$

So making two Blackwell-Cover Guesses has exactly the same success probability as making a single guess.

## Section III - Guessing a Trifecta Order with Two Observations

As in Section I, we assume that we are trying to guess the exact order of the probabilities of three sets in three sample spaces. We assume that these probabilities are $a > b > c$, as in Section I. We recapitulate the better one-observation strategy obtained in Section I – choose one of the three sets equiprobably, and make an observation in its associated sample space. If the observation is in the target set, guess that the target set has probability $a$ and flip a fair coin to decide which of the other two sets has the smaller probability. If the observation is not in the target set, guess that the target set has probability $c$ and flip a fair coin to decide which of the other two sets has the larger probability. The probability is $1/6 (1 + a - c)$ that this strategy will result in a successful trifecta guess.

An obvious improvement suggests itself – and will be used again in the next section. The first observation, as described above, results in a decision as to whether to guess that the target set has the highest probability $a$ or the lowest probability $c$. Since we have another observation at our disposal, use it rather than a coin flip to guess which of the two sets other than the target set has the higher probability.

With the first observation, we will guess the set with the largest probability correctly if we equiprobably choose it as the target set and the random observation in the associated sample space lies in the target set, a combined probability of $a/3$. The probability of successfully guessing which of the remaining two sets has the larger probability is $½(1 + b - c)$. So the probability of a correct trifecta guess is $a(1 + b - c)/6$ when the first observation correctly guesses the set with the largest probability.

With the first observation, we will guess the set with the smallest probability correctly if we equiprobably choose it as the target set and the random observation in the associated sample space lies outside the target set, a combined probability of $(1-c)/3$. The probability of a successfully guessing which of the remaining two sets has the larger probability is $½(1 + a - b)$. So the probability of a correct trifecta guess is $(1-c)(1 + a - b)/6$ when the first observation correctly guesses the set with the smallest probability.

So the combined probability of a successful trifecta guess for this strategy is seen to be, after a little algebraic simplification, $((1-c)(1 + 2a - b) + ab)/6$. From both logical and algebraic considerations, this is seen to strictly dominate the success probability for a correct guess with a single observation.

## Section IV - Blackwell-Cover Guessing Strategies for Two Sets Given Three Observations

The most obvious strategy is to pick one of the two sets equiprobably and make three observations of the sample space in which it resides. If at least two of the observations result in points which lie within the chosen set, guess that the target set has the larger probability; otherwise, guess that the other set has the larger probability.

**Theorem 3** - Let $S_k$ be a set, let $\mathscr{F}_k$ be a $\sigma$-field of subsets of $S_k$, $P_k$ a probability measure on $\mathscr{F}_k$ for $k = 1,2$. Let $A_k \in \mathscr{F}_k$ for $k = 1,2$. Let $a = P_1(A_1)$ and $b = P_2(A_2)$, and assume WLOG that $a > b$. Then the probability of a successful guess using the above strategy (three observations from an equiprobably chosen set) is $½ (a^3 + 3a^2(1-a) + (1-b)^3 + 3(1-b)^2b)$.

**Proof:**. With probability ½, we will choose our observations from the sample space containing $A_1$. The probability that two or three of those observations will belong to $A_1$ is $a^3 + 3a^2(1-a)$. So the combined probability of choosing the sample space containing $A_1$ and having two or three of the observations belong to $A_1$ is $½ (a^3 + 3a^2(1-a))$. Similarly, the combined probability of choosing the sample space containing $A_2$ and having two or three of the observations not belong to $A_2$ (so that the strategy guesses correctly) is $½ ((1-b)^3 + 3(1-b)^2b)$. The theorem follows. █

One would expect that making three observations gives us a higher probability of successfully guessing the set with the larger probability. Although this is mostly true, it fails when either both sets have high probability or both sets have low probability, as can be seen from Table 1 presented following the proof of Cor. 5.1.

**W**e can modify the strategy used in Theorem 3 so that the third observation is not made in the cases where the issue is already decided because we have had two observations, both of which are either in or not in the target set. If the two observations have resulted as one in the target set and one not in the target set, flip a coin to guess which of the two sets has the larger associated probability.

**Cor. 3.1** – The success probability of the modified strategy described above is

$$½ (a^2 + (2a(1-a))a + (1-b)^2 +2b(1-b)(1-b)) = ½ (3a^2 - 2a^3 + (1-b)^2(1+2b)).$$

This is the same success probability as in Theorem 3, although fewer observations are required.

**Proof:** The first and third term in the first expression above are the probabilities that only two observations will be required to make the correct guess, and the second and fourth terms are the probabilities when three observations are required. Showing the equality of the two success probabilities simply requires expanding and checking terms. █

In Table 1, $a = P_1(A_1)$ and $b = P_2(A_2)$, and assume WLOG that $a > b$. The column labeled **1 obs** is the probability of a successful guess using the single-observation strategy outlined in Theorem 1, and the column labeled **3 obs** is the probability of a successful guess using the three-observation strategy outlined in Theorem 3. The rows colored red are the ones for which the single-observation strategy outlined in Theorem 1 yields a higher probability of a successful guess than the three-observation strategy outlined in Theorem 3.

We observed in ([6]) that, given two observations, the success probability for Stay on Success was identical to the success probability for the single-observation strategy of Theorem 1. We also observed that the success probability for Switch on Failure did not dominate, and was not dominated by, the single observation strategy of Theorem 1.

The two-observation Stay on Success and Switch on Failure strategies “break ties” by flipping a fair coin. Since the single observation strategy of Theorem 1 is superior to flipping a fair coin, and both Stay on Success and Switch on Failure require making observations in both sample spaces, a natural approach would be to augment these strategies by breaking ties using the single observation strategy of Theorem 1.

## Stay on Success (Three Observations Variation)

**Theorem 4 –** We are allowed three observations, but this strategy does not always use all three. We initially use the Stay on Success strategy where two observations are initially made; but if only one observation is in the target set in the associated sample space, as Example 2 suggests we “break the tie” by using the single observation Blackwell-Cover Guessing Strategy. The probability of a successful guess is $½ (a^2 + (1-b)^2 + (a(1-a)+b(1-b)) (1 + a - b))$.

**Proof:** We choose the set $A_1$ (the set with the largest associated probability) with probability ½, and make two observations. The probability that both observations will belong to $A_1$ is $a^2$, in which case the guess is correct. The probability that precisely one of the two observations will belong to $A_1$ is $2a(1-a)$. In this case, we use the remaining observation to guess via the Blackwell-Cover Guessing Strategy which of the two sets $A_1$ and $A_2$ has the higher associated probability; we know that this is $½ (1 + a – b) > ½$ from previous work. Had we only been allotted two observations, instead of using the Blackwell-Cover Strategy, we would have flipped a fair coin with probability ½ of making a successful guess. So, in the case where we chose to make our observations in the sample space in which $A_1$ resides, our probability of a success guess is seen to be $½ (a^2 + 2a(1-a)( ½ (1+a-b))$. The difference between this and the same computation in Stay on Success with only two observations is the factor representing the case with only one of the two observations belonging two $A_1$ was $2a(1-a) ( ½ )$, representing the difference between using the single observation Blackwell-Cover Guessing Strategy as opposed to flipping a fair coin.

Similarly, if we choose to make the initial two observations in $A_2$, the probability of making a successful guess is be $½ ((1-b)^2 + 2b(1-b)( ½ (1+a-b))$. The formula in Theorem 4 follows. █

It is clear that the success probability of the three observation strategy outlined in Theorem 4 is strictly larger than the success probability associated with the two observation Stay on Success strategy, the result of replacing ½ with $½ (1+ a - b)$ at the appropriate point in the proof given in ([ ]) (and essentially reprised in the above argument). However, not all of the allotted three observations have been used, as whenever two observations resulted in both either belonging to or not belonging to the target set, no further observation was done.

**Cor. 4.1 –** The strategy employed in Theorem 4 dominates the strategy employed in Theorem 3.

**Proof:** This requires that we show

$$½ (a^3 + 3a^2(1-a) + (1-b)^3 +3(1-b)^2b) \leq ½ (a^2 + (1-b)^2 + (a(1-a)+b(1-b)) (1 + a - b))$$

After some expanding, canceling, and collecting, we see that his is equivalent to showing

$$a(1-a)^2 – b(1-b)^2 +ab(a-b) \geq 0$$

This can be regrouped as

$$(a-b) - 2(a^2 - b^2) + (a^3 - b^3) + ab(a-b) \geq 0$$

We can factor out $(a-b)$ to get

$$(a-b)(1 - 2(a+b) + (a^2 + 2ab + b^2)) \geq 0$$

But this is equivalent to

$$(a - b)\,(1 - (a+b))^2 \geq 0$$

This is obviously true (and helps us realize that the strategies of Theorems 3 and 4 have equal success probabilities when $a + b = 1$). █

## Switch on Failure (Three Observations Variation)

In this strategy, we choose one of the two sets equiprobably and perform the first of the two observations. If the first element observed belongs to the target set, we then randomly observe the second element. If the second element also belongs to the target set, we guess that the target set has the larger probability. If the second element does not belong to the target set, we break the tie by using the procedure outlined in Theorem 1.

If the first element does not belong to the target set, we “switch on failure”, switching our choice of target set to the other set. If the second element belongs to the (new) target set, we guess that that set is the one with the higher probability. If the second element does not belong to the (new) target set, we again break the tie by using the procedure outlined in Theorem 1 to guess which set has the larger probability.

We modify the chart used for Switch on Failure in ([6]) by substituting $½ (1+a-b)$, the success probability of a guess using the procedure outlined in Theorem 1, for ½ , which occurred in ([ ]) as the result of the flip of a fair coin. We write $A = A_1$ and $B = A_2$ both for consistency of notation with ([6]) and for ease of reading.

**Theorem 5** – The success probability of Switch on Failure is $¼ (1 + a - b)^2 (2 – (a-b))$

**Proof:** In the table below, $1^{st}$ choice refers to the initial equiprobable choice of set. $2^{nd}$ choice is the same set if the first element observed belongs to it, and is the other set if the first element observed does not belong to it. **Comb Prob** is the combined probability of making the first choice of set and having the first and second elements observed in the locations described in the $2^{nd}$ and $4^{th}$ columns in the table below. **Prob of Correct Guess** is the probability of making the correct guess as to the set with the larger probability, given the conditions described in that row.

| $1^{st}$ choice | $1^{st}$ element | $2^{nd}$ choice | $2^{nd}$ element | **Comb Prob** | **Prob of Correct Guess** |
| --- | --- | --- | --- | --- | --- |
| A | in A | A | in A | $½ a^2$ | 1 |
| A | in A | A | not in A | $½ a(1-a)$ | $½ (1+a-b)$ |
| A | not in A | B | in B | $½ (1-a)b$ | 0 |
| A | not in A | B | not in B | $½ (1-a)(1-b)$ | $½ (1+a-b)$ |
| B | in B | B | in B | $½ b^2$ | 0 |
| B | in B | B | not in B | $½ b(1-b)$ | $½ (1+a-b)$ |
| B | not in B | A | in A | $½(1-b)a$ | 1 |
| B | not in B | A | not in A | $½ (1-b)(1-a)$ | $½ (1+a-b)$ |

The probability of success for this strategy is therefore

$$½ (a^2 + (1-b)a) + ¼ (1+a-b)(a(1-a)+b(1-b)+2(1-b)(1-a))$$

After some simplification, this reduces to $¼ (1 + a - b)^2 (2 – (a-b))$. █

**Cor. 5.1 –** In the three observation case, Switch on Failure dominates Stay on Success.

**Proof:** This result was suggested by Table 1 on the following page. The corollary’s veracity reduces to showing the following inequality.

$$(a^2 + (1-b)^2 + (a(1-a)+b(1-b)) (1 + a - b)) \leq \frac{1}{4} (1 + a - b)^2 (2 - (a-b)).$$

The author shame-facedly confesses that he did not fancy the task of verifying this, so he solicited the assistance of ChatGPT, which subtracted the left from the right side, and factored the result to show that the problem was equivalent to showing $0 \leq \frac{1}{4} (a - b)(a + b - 1)^2$. The author was grateful and wishes to acknowledge its assistance. █

| | a | b | 1 obs | 3 obs | 3 obs | 3 obs |
|---|---|---|---|---|---|---|
| | | | | in same set | stay on success | switch on failure |
| | | | | | | |
| | 0.9 | 0.1 | 0.9 | 0.972 | 0.972 | 0.972 |
| | 0.9 | 0.2 | 0.85 | 0.934 | 0.9375 | 0.9392 |
| | 0.9 | 0.3 | 0.8 | 0.878 | 0.89 | 0.896 |
| | 0.9 | 0.4 | 0.75 | 0.81 | 0.8325 | 0.8438 |
| | 0.9 | 0.5 | 0.7 | 0.736 | 0.768 | 0.784 |
| | 0.9 | 0.6 | 0.65 | 0.662 | 0.6995 | 0.7182 |
| | 0.9 | 0.7 | 0.6 | 0.594 | 0.63 | 0.648 |
| | 0.9 | 0.8 | 0.55 | 0.538 | 0.5625 | 0.5747 |
| | | | | | | |
| | 0.8 | 0.1 | 0.85 | 0.934 | 0.9375 | 0.9393 |
| | 0.8 | 0.2 | 0.8 | 0.896 | 0.896 | 0.896 |
| | 0.8 | 0.3 | 0.75 | 0.84 | 0.8425 | 0.8438 |
| | 0.8 | 0.4 | 0.7 | 0.772 | 0.78 | 0.784 |
| | 0.8 | 0.5 | 0.65 | 0.698 | 0.7115 | 0.7183 |
| | 0.8 | 0.6 | 0.6 | 0.624 | 0.64 | 0.648 |
| | 0.8 | 0.7 | 0.55 | 0.556 | 0.5685 | 0.5748 |
| | | | | | | |
| | 0.7 | 0.1 | 0.8 | 0.878 | 0.89 | 0.896 |
| | 0.7 | 0.2 | 0.75 | 0.84 | 0.8425 | 0.8438 |
| | 0.7 | 0.3 | 0.7 | 0.784 | 0.784 | 0.784 |
| | 0.7 | 0.4 | 0.65 | 0.716 | 0.7175 | 0.7182 |
| | 0.7 | 0.5 | 0.6 | 0.642 | 0.646 | 0.648 |
| | 0.7 | 0.6 | 0.55 | 0.568 | 0.5725 | 0.5747 |
| | | | | | | |
| | 0.6 | 0.1 | 0.75 | 0.81 | 0.8325 | 0.8438 |
| | 0.6 | 0.2 | 0.7 | 0.772 | 0.78 | 0.784 |
| | 0.6 | 0.3 | 0.65 | 0.716 | 0.7175 | 0.7182 |
| | 0.6 | 0.4 | 0.6 | 0.648 | 0.648 | 0.648 |
| | 0.6 | 0.5 | 0.55 | 0.574 | 0.5745 | 0.5747 |
| | | | | | | |
| | 0.5 | 0.1 | 0.7 | 0.736 | 0.768 | 0.784 |
| | 0.5 | 0.2 | 0.65 | 0.698 | 0.7115 | 0.7183 |
| | 0.5 | 0.3 | 0.6 | 0.642 | 0.646 | 0.648 |
| | 0.5 | 0.4 | 0.55 | 0.574 | 0.5745 | 0.5747 |
| | | | | | | |
| | 0.4 | 0.1 | 0.65 | 0.662 | 0.6995 | 0.7183 |
| | 0.4 | 0.2 | 0.6 | 0.624 | 0.64 | 0.648 |
| | 0.4 | 0.3 | 0.55 | 0.568 | 0.5725 | 0.5747 |
| | | | | | | |
| | 0.3 | 0.1 | 0.6 | 0.594 | 0.63 | 0.648 |
| | 0.3 | 0.2 | 0.55 | 0.556 | 0.5685 | 0.5747 |
| | | | | | | |
| | 0.2 | 0.1 | 0.55 | 0.538 | 0.5625 | 0.5747 |

**Table 1**

## Discussion and Outlook

It is shown in ([4]) that it in many situations one need not have the possibility of an equiprobable choice of which experiment to observe in order to successfully guess which experiment will produce the larger numerical outcome. It is also shown in ([5]) that the Blackwell-Cover Guessing Strategy can be used to separate coins with differing heads probabilities into subsets of unseen coins with different means of heads probabilities. One can anticipate that these results are capable of greater generalization using the Blackwell-Cover Guessing Strategy outlined in this paper.

Additionally, there are two areas that immediately occurred to the author where these results might have useful applications. The first is that the Blackwell-Cover Guessing Strategy leaves at least half of the sets (or numbers) under consideration unobserved, and this might be useful when observations are expensive.

The second is that reaching conclusions about unobserved items may be valuable in quantum mechanics, where parameters are sometimes not defined until an observation takes place. The Blackwell-Cover Guessing Strategy may prove useful in reaching conclusions about these undefined parameters. This is just a surmise on the part of the author, who has no expertise in this area. Hopefully those with such expertise will look at it.